\documentclass[11pt]{article}
\usepackage{amsmath,amssymb,amsthm}
\usepackage[T1]{fontenc}
\usepackage{lmodern,microtype}
\usepackage{graphicx}
\usepackage{enumitem}
\usepackage{appendix}
\usepackage{tikz}
\usepackage{makecell}
\usepackage[all]{xy}
\usepackage[a4paper,top=1in,bottom=1in,left=1.25in,right=1.25in]{geometry}
\usepackage{pifont}

\setlist[enumerate,1]{leftmargin=*}
\setlist[itemize]{leftmargin=1em}

\usepackage[hidelinks]{hyperref}
\usepackage[capitalize,nameinlink]{cleveref}
\usepackage{aliascnt}

\theoremstyle{plain}
\newtheorem{theorem}{Theorem}[section]

\newaliascnt{lemma}{theorem}
\newtheorem{lemma}[lemma]{Lemma}
\aliascntresetthe{lemma}

\newaliascnt{proposition}{theorem}

\aliascntresetthe{proposition}

\newaliascnt{corollary}{theorem}

\aliascntresetthe{corollary}

\theoremstyle{definition}
\newaliascnt{definition}{theorem}

\aliascntresetthe{definition}

\newaliascnt{example}{theorem}

\aliascntresetthe{example}

\newaliascnt{conjecture}{theorem}

\aliascntresetthe{conjecture}

\theoremstyle{remark}
\newaliascnt{remark}{theorem}

\aliascntresetthe{remark}

\newaliascnt{question}{theorem}
\newtheorem{question}[question]{Question}
\aliascntresetthe{question}

\crefname{theorem}{Theorem}{Theorems}       \Crefname{theorem}{Theorem}{Theorems}
\crefname{lemma}{Lemma}{Lemmas}             \Crefname{lemma}{Lemma}{Lemmas}
\crefname{proposition}{Proposition}{Propositions} \Crefname{proposition}{Proposition}{Propositions}
\crefname{corollary}{Corollary}{Corollaries} \Crefname{corollary}{Corollary}{Corollaries}
\crefname{definition}{Definition}{Definitions} \Crefname{definition}{Definition}{Definitions}
\crefname{example}{Example}{Examples}       \Crefname{example}{Example}{Examples}
\crefname{remark}{Remark}{Remarks}          \Crefname{remark}{Remark}{Remarks}
\crefname{question}{Question}{Questions}    \Crefname{question}{Question}{Questions}
\crefname{conjecture}{Conjecture}{Conjectures} \Crefname{conjecture}{Conjecture}{Conjectures}

\crefname{equation}{Equation}{Equations}    \Crefname{equation}{Equation}{Equations}
\crefname{figure}{Figure}{Figures}          \Crefname{figure}{Figure}{Figures}
\crefname{table}{Table}{Tables}             \Crefname{table}{Table}{Tables}

\renewenvironment{proof}[1][\proofname]{\par\pushQED{\qed}\noindent\textbf{#1.}\ }{\popQED\par\smallskip}
\newcommand{\printreferences}{%
  \begingroup\small
  \let\originalbibitem\bibitem
  \renewcommand{\bibitem}[2][]{\originalbibitem[##2]{##2}}%
  \bibliographystyle{alpha}%
  \bibliography{refs}%
  \endgroup}

\newcommand{\C}{\mathcal C}
\newcommand{\T}{\mathcal T}
\newcommand{\Oc}{\mathcal O}
\newcommand{\gl}{\mathfrak{gl}}
\DeclareMathOperator{\Ext}{Ext}
\DeclareMathOperator{\pd}{pd}
\DeclareMathOperator{\findim}{findim}
\DeclareMathOperator{\Res}{Res}

\title{On the Uniqueness of Tilting Modules\\in Essentially Finite Highest Weight Categories}
\author{Shunsuke Hirota\\[2pt]
  \small Department of Mathematics, Kyoto University\\
  \small \href{mailto:shun299509732@gmail.com}{\texttt{shun299509732@gmail.com}}}
\date{December 3, 2026}
\hypersetup{pdftitle={On the Uniqueness of Tilting Modules in Essentially Finite Highest Weight Categories}}
\begin{document}
\maketitle
\begin{abstract}

Let $\C$ be an abelian length category with enough projectives,
a simple-preserving duality and finite finitistic dimension. We prove that
any two interval-finite highest weight structures on $\C$ for which all
tilting objects have finite projective dimension in $\C$ have the same
tilting subcategory. In the finite case this recovers Coulembier's
uniqueness theorem for highest weight structures. The result applies to
category $\Oc$ for basic classical Lie superalgebras, where nonconjugate
Borel subalgebras can define different highest weight structures with the
same tilting. The author believes that this invariant may lead to a
classification of blocks of super category $\Oc$ up to Morita equivalence.

We also characterize the objects of finite projective dimension in the
same setting. This gives a conceptual generalization of Coulembier and
Serganova's characterization by Kac and dual Kac flags for $\gl(m|n)$.
\end{abstract}

\section{Introduction}\label{sec:intro}

Highest weight categories occur throughout representation theory
\cite{CPS}. A guiding example is the Bernstein--Gelfand--Gelfand
category $\Oc$ of a complex semisimple Lie algebra \cite{BGG}.
Each block has finitely many simple objects and admits a contravariant
duality fixing their isomorphism classes. The Verma modules, induced from
one-dimensional representations of a Borel subalgebra, are its standard
objects.

Verma modules are among the most accessible objects of $\Oc$. Their
construction uses a Borel, so it is natural to ask whether one can recognize
them from the abelian category alone. Coulembier proved that a finite highest
weight category with a simple-preserving duality determines its standard
objects, and used this to classify the blocks of ordinary category $\Oc$ up
to equivalence \cite[Theorems~2.1.1 and~4.2.1]{Co1}. His uniqueness result
also holds in the upper finite and lower finite settings of
Brundan--Stroppel \cite[\S4.3.1]{Co1}, \cite[Theorem~4.2.1]{Co2}.
Mazorchuk and Persson Westin proved the analogous uniqueness for
standardly stratified algebras \cite[Theorem~2]{MPW}.

Category $\Oc$ for a basic classical Lie superalgebra supplies examples
whose weight orders are neither upper finite nor lower finite. Nonconjugate
Borel subalgebras with the same even part can give different standard objects
in the same block. Consider the principal block for $\gl(1|1)$. Its basic
algebra is the Brundan--Stroppel diagram algebra $K_1^\infty$
\cite[\S6.7]{BS}, \cite[p.~380]{BS4}. Its quiver is
\[
  \cdots \ \rightleftarrows\ i-1\
  \mathrel{\mathop{\rightleftarrows}^{a_{i-1}}_{b_{i-1}}}\ i\
  \mathrel{\mathop{\rightleftarrows}^{a_i}_{b_i}}\ i+1\
  \rightleftarrows\ \cdots .
\]
Here $a_i:i\to i+1$ and $b_i:i+1\to i$. Composing from right to left,
the relations are $a_{i+1}a_i=b_i b_{i+1}=0$ and
$b_i a_i=a_{i-1}b_{i-1}$. The two Borels give two choices of standard
module with head $L_i$. Both have length two, with socle $L_{i-1}$ for
one choice and $L_{i+1}$ for the other. In either structure the
indecomposable tiltings are exactly the projective-injectives $P_i$.
Each has length four, with head and socle $L_i$ and middle layer
$L_{i-1}\oplus L_{i+1}$.

This coincidence persists in higher rank. As seen in the work of Cheng,
Lam and Wang \cite[Theorem~6.10]{CLW} and of Chen, Cheng and Coulembier
\cite[Theorem~3.5]{CCC}, distinct highest weight structures arising
from different Borel subalgebras can have the same tilting objects.

We work over an algebraically closed field $\Bbbk$ of characteristic zero. The finitistic
dimension $\findim\C$ is the supremum of the finite projective dimensions
of objects of $\C$. By a simple-preserving duality we mean an exact
contravariant equivalence $D$ such that $D^2\cong\mathrm{Id}$ and
$DL\cong L$ for each simple object $L$.

\begin{theorem}\label{thm:main}
Let $\C$ be a Hom-finite $\Bbbk$-linear abelian length category with
enough projectives, a simple-preserving duality and finite finitistic
dimension. Suppose $\C$ carries two highest weight structures. If, for
each structure and each weight $\lambda$, the characteristic tilting
object $T(\lambda)$ belongs to $\C$ and has finite projective dimension,
then the two tilting subcategories coincide.
\end{theorem}

Here and throughout, a highest weight structure is understood in the
sense of Brundan--Stroppel \cite[Definition~3.7\textup{(HW)}]{BS},
with an interval-finite weight poset. The highest weight categories
considered here are called essentially finite highest weight categories.
The tilting subcategory consists of all finite direct sums and direct
summands of the $T(\lambda)$.

For a finite highest weight category, its characteristic tilting module
determines its standard modules \cite[Lemma~2.18]{FKR}. Since such a
category has finite global dimension, \cref{thm:main} recovers
Coulembier's finite uniqueness theorem. Coulembier's proof detects maximal
weights from composition multiplicities.

Mazorchuk's bounds on finitistic dimension and on the projective
dimensions of tilting modules \cite[Theorem~3]{Ma} give an application
to blocks of parabolic category $\Oc$ for complex basic classical Lie
superalgebras.

In super category $\Oc$, this also gives an intrinsic characterization
of the modules that acquire a Verma flag on restriction to the even
subalgebra. Indeed, $\Res M$ has a Verma flag precisely when
$\Ext^j(\Res M,U)=0$ for all even tilting modules $U$ and $j>0$. This
follows from the standard-flag criterion \cite[\S3]{BS}, since each
even costandard has a finite resolution by even tiltings.

The author finds the following question particularly interesting.

\begin{question}\label{que:borels}
Fix an indecomposable atypical block of category $\Oc$ for a basic
classical Lie superalgebra. Does every highest weight structure on this
block arise from a Borel subalgebra?
\end{question}

A similar argument characterizes the objects of finite projective dimension.

\begin{theorem}\label{thm:finite-pd}
Let $\C$ be as in \cref{thm:main}. Choose any highest weight structure
on $\C$ satisfying the tilting hypothesis of that theorem, and write
$\mathcal F(\Delta)$ and $\mathcal F(\nabla)$ for its subcategories of
standard-filtered and costandard-filtered objects, respectively.
An object $M\in\C$ has finite projective dimension if and only if it
admits both a finite resolution by objects of $\mathcal F(\Delta)$ and
a finite coresolution by objects of $\mathcal F(\nabla)$.
\end{theorem}

For the distinguished Borel of $\gl(m|n)$, the resolution condition is
equivalent to admitting a Kac flag, and the coresolution condition is
equivalent to admitting a dual Kac flag. Thus \cref{thm:finite-pd}
recovers Coulembier and Serganova's characterization of the modules of
finite projective dimension as the intersection of these two flag
subcategories \cite[Proposition~4.4, Lemma~4.6 and proof of Theorem~4.1]{CS}.

\paragraph{Use of AI.}
The theorem and its proof arose in conversations between the author and
ChatGPT 6.2 Astra about the classification of blocks of super category
$\Oc$ up to Morita equivalence. Astra initially produced almost all of
the proof. The author worked through its details and rewrote it in his
own words.

In the same conversations, Astra suggested using Brundan and Goodwin's
Whittaker coinvariants functor \cite{BG} to characterize intrinsically the
pair of subcategories of modules with a Kac flag or a dual Kac flag for
$\gl(m|n)$. It claimed that combining this characterization with
\cref{thm:main} would recover the pair of highest weight structures attached to
the distinguished and antidistinguished Borels. It further claimed that
this would settle the Morita equivalence problem for the atypical blocks
considered in \cite[\S4.8]{BG}, with no equivalences beyond the known
symmetries. Astra proposed a similar classification for blocks of the
quotient category $\overline{\Oc}$ for the principal finite $W$-superalgebra
and claimed a counterexample to \cite[Conjecture~4.37]{BG}. It also
claimed that the diagram algebra $K_n^\infty$ has exactly two highest
weight structures.

The author has not verified these further claims, although he finds the
ideas plausible. He has no present plans to write a paper on them on his
own. If a reader emails him to express interest, he will send them his
conversations with Astra by email.

\paragraph{Acknowledgments.}
This work was supported by JSPS KAKENHI Grant Number JP25KJ1664.

\section{Uniqueness of the tilting subcategory}\label{sec:proof}

For a full subcategory $\mathcal U$ of $\C$, write
$\operatorname{thick}(\mathcal U)$ for the smallest triangulated
subcategory of $D^b(\C)$ containing $\mathcal U$ and closed under direct
summands. We regard objects of $\C$ as complexes in degree zero.

\begin{lemma}\label{lem:comparison}
Let $\C$ be a Hom-finite $\Bbbk$-linear abelian category with a duality
$D$, and let $\T_1,\T_2$ be full additive subcategories closed under
isomorphisms and direct summands. For each $i=1,2$, suppose that
$\Ext^j_{\C}(U,V)=0$ for all $U,V\in\T_i$ and $j>0$, and that
$DU\cong U$ for each indecomposable $U\in\T_i$.
If $\operatorname{thick}(\T_1)=\operatorname{thick}(\T_2)$ in
$D^b(\C)$, then $\T_1=\T_2$.
\end{lemma}

\begin{proof}
Take a nonzero indecomposable $M\in\T_2$. By the Ext vanishing for
$\T_1$, the canonical functor $K^b(\T_1)\to D^b(\C)$ is fully faithful
with image $\operatorname{thick}(\T_1)$ \cite[Lemma~7.1.1]{Kr}.
By hypothesis $M$ lies in this image. Choose a bounded complex
$C^\bullet$ of objects of $\T_1$ isomorphic to $M$ in $D^b(\C)$.
Since $\T_1$ is Krull--Schmidt, we may take $C^\bullet$ minimal,
meaning that its differentials are radical. Such a complex is unique
in its homotopy class up to chain isomorphism \cite[Lemma~2.6]{Gr}.

Apply $D$ termwise and reverse degrees. The resulting complex
$DC^\bullet$ is again minimal, since $D$ preserves the radical. Its
terms belong to $\T_1$, and it represents $DM\cong M$. Full faithfulness
therefore gives a homotopy equivalence $C^\bullet\simeq DC^\bullet$,
so the uniqueness of minimal complexes gives a chain isomorphism
between them. In particular $C^i\cong D(C^{-i})$. Each term is a
finite sum of self-dual indecomposables, so $C^i\cong C^{-i}$ for all
$i$. Thus the extreme nonzero degrees are $-r$ and $r$ for some $r\ge0$.

Following Mazorchuk and Ovsienko \cite[proof of Proposition~1]{MO},
choose an isomorphism $u:C^{-r}\to C^r$. This is the only degree where
$C^\bullet$ and $C^\bullet[2r]$ can overlap. Taking $u$ in that degree
and zero elsewhere defines a chain map $C^\bullet\to C^\bullet[2r]$.
A null-homotopy would express its component in degree $-r$ as
$u=d^{r-1}h^{-r}+h^{-r+1}d^{-r}$. Both summands lie in the radical,
whereas $u$ is an isomorphism between nonzero objects. The map therefore
gives a nonzero element of
\[
 \operatorname{Hom}_{K^b(\T_1)}(C^\bullet,C^\bullet[2r])
 \cong \operatorname{Hom}_{D^b(\C)}(M,M[2r])
 = \Ext^{2r}_{\C}(M,M).
\]
The Ext vanishing for $\T_2$ forces $r=0$. Hence $M\cong C^0\in\T_1$.
This proves $\T_2\subseteq\T_1$ by additivity. Reversing the roles of
$\T_1$ and $\T_2$ proves equality.
\end{proof}

\begin{lemma}\label{lem:embedding}
In either highest weight structure of \cref{thm:main}, every object
with a standard flag embeds in a tilting object with standard-filtered
cokernel.
\end{lemma}

\begin{proof}
For a standard object $\Delta(\lambda)$, take the defining inclusion
$\Delta(\lambda)\hookrightarrow T(\lambda)$ \cite[\S4.3]{BS}. For the
induction step, let $0\to Y\to X\xrightarrow{p}\Delta(\lambda)\to0$
be the last step in a standard flag. By induction there is an embedding
$i:Y\hookrightarrow T'$ with standard-filtered cokernel. Since
$\Ext^1(\Delta(\lambda),T')=0$, the map $i$ extends to $f:X\to T'$.
Write $j:\Delta(\lambda)\hookrightarrow T(\lambda)$ for the defining
inclusion. Then $(f,jp):X\to T'\oplus T(\lambda)$ is injective:
its kernel lies in $Y$ and $f|_Y=i$. Projection onto the second summand
gives a short exact sequence
$0\to \operatorname{coker}i\to\operatorname{coker}(f,jp)\to
\operatorname{coker}j\to0$. Both end terms have standard flags, hence
so does the middle term.
\end{proof}

\begin{proof}[Proof of \cref{thm:main}]
Fix either highest weight structure and write $\T$ for its tilting
subcategory. We show that $\T$ generates
$\operatorname{Perf}(\C)=\operatorname{thick}(\operatorname{proj}\C)$,
where $\operatorname{proj}\C$ denotes the projective objects of $\C$.
Every tilting object has finite projective dimension by hypothesis.
Its finite projective resolution gives
$\operatorname{thick}(\T)\subseteq\operatorname{Perf}(\C)$.

For the reverse inclusion, let $P$ be projective. It has a standard
flag. Starting with $X_0=P$, use \cref{lem:embedding} to form exact
sequences $0\to X_i\to T_i\to X_{i+1}\to0$, with $T_i\in\T$ and
each $X_{i+1}$ standard-filtered. All $X_i$ have finite projective
dimension by induction, since the $T_i$ do. Write $f=\findim\C$.
Standard--costandard orthogonality gives $\Ext^j(X_{f+1},T_i)=0$
for $j>0$ \cite[\S3]{BS}. Dimension shifting along the first $f$
sequences now gives
\[
 \Ext^1(X_{f+1},X_f)\cong\Ext^{f+1}(X_{f+1},P)=0,
\]
because $\pd X_{f+1}\le f$. Thus the sequence starting at $X_f$ splits,
so $X_f$ is a summand of $T_f$ and belongs to $\T$. The exact
sequences for $i<f$ give triangles in $D^b(\C)$. Descending from $X_f$
to $X_0=P$ shows that $P\in\operatorname{thick}(\T)$.
Consequently both tilting subcategories generate $\operatorname{Perf}(\C)$.

Standard--costandard orthogonality gives $\Ext^{>0}(\T,\T)=0$ for each
structure. Since $D$ fixes each simple,
it interchanges the standard and costandard of each label. It therefore
preserves tiltings and their highest labels, and uniqueness of the
indecomposable tilting of a given highest weight gives
$DT(\lambda)\cong T(\lambda)$. Now \cref{lem:comparison} applies to the
two tilting subcategories.
\end{proof}

\section{Finite projective dimension}\label{sec:finite-pd}

\begin{proof}[Proof of \cref{thm:finite-pd}]
By the proof of \cref{thm:main}, the tilting subcategory $\T$ of the
chosen structure generates $\operatorname{Perf}(\C)$ as a thick
subcategory. Since $D$ preserves $\T$, it also preserves
$\operatorname{Perf}(\C)$. Thus if $M$ has
finite projective dimension, both $M$ and $DM$ have finite projective
resolutions. Dualizing the latter gives a finite injective coresolution
of $M$. These two sequences have the required terms, since
projectives have standard flags and injectives have costandard flags.
In particular, every projective has finite injective dimension.

Conversely, first use the resolution by standard-filtered objects to
find a standard-filtered syzygy of $M$. If the given resolution has length $a$,
put $X=\Omega^a M$, with $\Omega^0 M=M$. For every $\lambda$,
standard--costandard orthogonality and dimension shifting give
$\Ext^1(X,\nabla(\lambda))\cong\Ext^{a+1}(M,\nabla(\lambda))=0$.
The standard flag criterion now applies \cite[Theorem~3.14]{BS}.
It suffices to prove that $X$ has finite projective dimension.

Now let $b$ be the length of the coresolution by costandard-filtered
objects. Orthogonality gives $\Ext^j(A,M)=0$ for every
$A\in\mathcal F(\Delta)$ and $j>b$. This uniform vanishing in high
degrees passes from any object $Y$ to its syzygy $K$. Indeed, for
$0\to K\to P\to Y\to0$ with $P$ projective, the long exact Ext
sequence places $\Ext^j(A,K)$ between $\Ext^{j-1}(A,Y)$ and
$\Ext^j(A,P)$, and $P$ has finite injective dimension. Applying this
to the first $a$ syzygies gives an $s\ge0$ such that
$\Ext^j(A,X)=0$ for all $A\in\mathcal F(\Delta)$ and $j>s$.

To obtain a finite tilting coresolution of $X$, start with $X_0=X$
and iterate the construction of \cref{lem:embedding}. This gives short exact
sequences $0\to X_i\to T_i\to X_{i+1}\to0$ with $T_i\in\T$ and
$X_{i+1}\in\mathcal F(\Delta)$. Since $X_{s+1}$ has a standard flag
and each $T_i$ has a costandard flag, dimension shifting gives
\[
  \Ext^1(X_{s+1},X_s)\cong\Ext^{s+1}(X_{s+1},X)=0.
\]
Thus $X_s$ is a direct summand of $T_s$, so the coresolution ends at
$X_s\in\T$. All its terms are perfect by hypothesis, hence $X$ is
perfect as well.
\end{proof}

\printreferences
\end{document}